\documentclass[11pt,a4paper]{amsart}
\usepackage{cmap}
\usepackage[T1]{fontenc}
\usepackage[utf8]{inputenc}
\usepackage[english]{babel}
\usepackage{amsmath,amssymb,amsthm}
\usepackage[left=27mm,right=27mm,top=23mm,bottom=25mm,footskip=11mm]{geometry}
\usepackage[unicode,hidelinks,bookmarksnumbered]{hyperref}
\hypersetup{pdftitle={Realizing Gram Matrices on Atoms of Equal Mass},pdflang=en-US}

\newcommand{\R}{\mathbb R}
\newcommand{\E}{\mathbb E}
\newcommand{\PP}{\mathbb P}
\newcommand{\op}{\mathrm{op}}
\newcommand{\Frob}{\mathrm F}
\newcommand{\T}{\mathsf T}
\newcommand{\ind}{\mathbf 1}
\DeclareMathOperator{\rank}{rank}
\DeclareMathOperator{\tr}{tr}
\theoremstyle{definition}
\newtheorem{theorem}{Theorem}
\newtheorem{lemma}{Lemma}

\title{On the realization of the Gram matrices by systems of uniformly bounded functions}
\author{K.\,S.~Ryutin}
\address{\textnormal{Lomonosov Moscow State University, Russia.}}
 \email{ kriutin@yahoo.com}

\begin{document}
\maketitle

Let $G$ be a positive semidefinite matrix of order $N$. We consider the following problem:  we look for functions $f_1,\ldots,f_N$ with Gram matrix
$G$ (the functions are defined on on the discrete space of $m$ points,
each of mass $1/m$). In other words, we require
\[
  \frac1m\sum_{i=1}^m f_j(i)f_\ell(i)=G_{j\ell}
  \qquad (1\le j,\ell\le N).
\]
We call such a system a \emph{realization} of $G$ on $m$ atoms of equal
mass. Its \emph{height} is $\max_{i,j}|f_j(i)|$.
How many atoms are needed to realize $G$, and how small can the height
be? We write $C_m(G)$ for the minimum height. If $G=0$, then $C_m(G)=0$
for every $m\ge1$.

 Similar questions arose in the theory of orthogonal series in 1920-30s: they are important when we try to extend some almost orthogonal system to an orthonormal one on a larger set. Olevskii \cite{Olebook} asked whether it is possible to realize any Gram matrix $G$ of  vectors $z_i\in \R^N,1\le j\le N$ such that   $\|G\|_{\op}\le 1$  with a system of functions $f_1,\dots, f_N\in L^{\infty}[0,1]$ with a uniformly bounded norm ? We require $<z_i,z_j>=(f_i,f_j)$ (the scalar products are taken in $\R^N$ and $L^2$) and $\|f_j\|\le K$ with some absolute $K>0.$

All matrices and functions are real unless otherwise stated.
We write $\|x\|$ and $\|x\|_\infty$ for the Euclidean and sup norms,
and $P_E$ for the orthogonal projection onto a subspace~$E$.
For a matrix $A$, we denote its transpose by $A^\T$, its Euclidean
operator norm by $\|A\|_{\op}$ and its Frobenius norm by
$\|A\|_{\Frob}=(\sum_{i,j}A_{ij}^2)^{1/2}$.
For symmetric matrices, $A\preceq B$ means that $B-A$ is positive
semidefinite. We write $\PP$ for probability, $\E$ for expectation and $\ind_B$ for
the indicator of an event~$B$. We denote standard Gaussian measure on
$\R^k$ by $\gamma_k$ and on a subspace $E$ by $\gamma_E$.
We use $\log$ for the natural logarithm. The positive constants $c,C$
and those implicit in $\asymp$ are absolute and may vary from line to line.

For the rest of the paper  we put $r=\rank G$, $\delta=\max_jG_{jj}$ and
$\lambda=\|G\|_{\op}$ --  the operator norm i.e. the largest eigenvalue of $G$.

We prove the following results.  
\begin{theorem}\label{th:given}
Let $G\succeq0$ be nonzero.
A realization exists if and only if $m\ge r$. In this case
\[
  \sqrt{\delta}\ \le\ C_m(G)\ \le\
  C\sqrt{\delta\min\left\{r,\log\frac{2\lambda}{\delta}\right\}}.
\]
\end{theorem}

Since $\delta\le\lambda\le\tr G\le N\delta$, the ratio $\lambda/\delta$
lies between $1$ and $N$. For a diagonal matrix 
$C_m(G)\asymp\sqrt\delta$. 

Now consider positive contractions $0\preceq G\preceq I_N$.
How large can $C_m(G)$ be if we prescribe the rank and an upper bound
on the diagonal entries?

\begin{theorem}\label{th:class}
Let $1\le r\le N$, $0<\Delta\le1$, and set
\[
 \mathcal G_{r,N}(\Delta)=
 \bigl\{G:\ 0\preceq G\preceq I_N,\ \rank G=r,\ \max_j G_{jj}\le\Delta\bigr\}.
\]
Then for every $m\ge r$,
\[
  \sup_{G\in\mathcal G_{r,N}(\Delta)} C_m(G)
  \ \asymp\
  \sqrt{\Delta\min\{r,\log(2N),\log(2/\Delta)\}}.
\]
Moreover, there is a matrix $G\in\mathcal G_{r,N}(\Delta)$ such that on every probability
space, every system $f_1,\ldots,f_N\in L_2$ with Gram matrix $G$ satisfies
\[
  \max_j\|f_j\|_{L_\infty}
  \ \ge\ c\sqrt{\Delta\min\{r,\log(2N),\log(2/\Delta)\}}.
\]
\end{theorem}

Taking $\Delta=1$, we see that every positive contraction of rank
$r\ge1$ admits a realization on $r$ atoms of equal mass with height
at most $C$. When $r=N$ and $\Delta=1/N$, the supremum over the class is of
order $\sqrt{\log(2N)/N}$.

We briefly describe some previous results.
Olevskii~\cite[Theorem~1]{Olevskii} (1969) proved that an extension to
an orthonormal basis exists if and only if $(u_j)$ is complete in
$L_2(E)$, $G_u$ is an orthogonal projection and $I-G_u$ has infinite
rank. The criterion gives no uniform bound on the basis functions
(see also Novikov~\cite[Theorem~15]{Novikov}).

For vectors $x_j,y_\ell$ in the unit ball of a real Hilbert space,
Grothendieck's inequality~\cite[Theorem~3.4]{Pisier} gives two families
of functions on a probability space with
$(f_j,h_\ell)=\langle x_j,y_\ell\rangle$ and $L_\infty$ norms at most
$\sqrt{K_G}$, where $K_G$ is the Grothendieck constant.
In $\R^r$, Kashin and Szarek~\cite[p.~936]{net} (2003) obtained an
absolute bound on $3r$ atoms of equal mass.

For a single family of vectors, Kashin and Szarek~\cite[p.~238, (4)--(6)]{KS}
proved by a random rotation that $C_N(G)\le C\sqrt{\delta\log(2N)}$.
Under the sole restriction $\delta\le1$ on a Gram matrix, the order
$\sqrt{\log(2N)}$ is sharp even on $[0,1]$. When only the off-diagonal
entries are prescribed, Kashin and Szarek~\cite[p.~239]{KS} obtained
the lower bound $c(\log N)^{1/4}$ for the worst-case height.

Megretski raised the off-diagonal problem in connection with quadratic
programming~\cite[p.~239]{KS}. For a symmetric matrix $B$ with zero
diagonal, the standard semidefinite relaxation of
$\max_{\varepsilon\in\{-1,1\}^N}\varepsilon^\T B\varepsilon$ replaces
the products $\varepsilon_j\varepsilon_\ell$ by inner products of unit
vectors. Charikar and Wirth~\cite{CW} (2004) used this relaxation to
obtain an $O(\log N)$-approximation algorithm and applied it to
correlation clustering.

Let $R_N$ be the least bound on the $L_\infty$ norms of functions on
$[0,1]$ needed to match the off-diagonal entries of the Gram matrix of
any $N$ unit vectors. Alon, Makarychev, Makarychev, and Naor~\cite[Lemma~2.3
and Theorems~3.3, 4.2]{AMMN} (2006) proved that the worst-case ratio
of the relaxed maximum to the original maximum over all such $B\ne0$
is $R_N^2\asymp\log N$ for $N\ge2$.

Kashin and Szarek~\cite[p.~238]{KS} and Pisier~\cite[Remark~3.7]{Pisier}
studied Olevskii's problem in matrix terms. They asked whether every
positive contraction admits a realization on $[0,1]$ with height bounded
by an absolute constant. Kashin~\cite[Theorem~1]{Kashin} (2022) matched
the off-diagonal entries of any real Gram matrix with functions of
constant modulus $\sqrt{2\lambda}$.

Liehr, Taylor, and Yu~\cite[Theorems~1.1 and~1.2]{LTY} (2026) realized
every positive contraction on $[0,1]$ with the sharp bound $1$.
Their result covers finite and countable Bessel sequences with Bessel
bound $1$ over $\R$ or $\mathbb C$. For $G_u\preceq I$ they obtained
an orthonormal extension with the sharp bound $a^{-1/2}$ on $A$,
without requiring completeness.

By~\cite[Proposition~2.3]{LTY},
\[
  G=\sum_{s=1}^M p_s z_sz_s^{\T},\qquad
  p_s>0,\qquad \sum_s p_s=1,\qquad z_s\in[-1,1]^N.
\]
Each $z_s$ belongs to
$(\ker G)^\perp$, since $u^\T Gu=\sum_s p_s\langle z_s,u\rangle^2$. Therefore applying
Carath\'eodory's theorem~\cite[\S\,17]{Rock} on the space of symmetric
operators on this $r$-dimensional subspace gives $M\le r(r+1)/2+1$. 
For $m\ge2M$, using some additional tricks we can realise $G$ on $m$ atoms of equal mass with height   $\sqrt2$.

Theorem~\ref{th:given} gives an absolute bound for every $m\ge r$,
since $\delta\log(2/\delta)$ is bounded for $0<\delta\le1$.
For general $G\succeq0$, it replaces the factor $\log(2N)$ in the
squared height bound of Kashin and Szarek by
$\min\{r,\log(2\lambda/\delta)\}$. For the class
$\mathcal G_{r,N}(\Delta)$, Theorem~\ref{th:class} shows that allowing
an arbitrary probability space leaves the order of the best uniform
bound unchanged.

\section{Preliminary linear algebraic reductions}\label{sec:reduce}

We first represent $G$ as the Gram matrix of vectors in $\R^r$.
We then describe all realizations of $G$ in terms of isometric embeddings.

By the spectral theorem~\cite[\S\,2.5]{HJ}, we can write $G=V\Sigma V^{\T}$,
where $\Sigma$ is the diagonal matrix of the $r$ positive eigenvalues
of $G$ and the columns of $V$ are corresponding orthonormal eigenvectors.
Set $A=\Sigma^{1/2}V^{\T}$ and denote its columns by $a_j$. Then
\begin{equation}\label{factor}
  A^{\T}A=G,\qquad \|a_j\|^2=G_{jj},\qquad AA^{\T}=\Sigma\preceq\lambda I_r.
\end{equation}

Let $A$ be any $r\times N$ matrix with $A^{\T}A=G$.
It has rank $r$ since $\ker A=\ker(A^\T A)$.
Vectors $f_1,\ldots,f_N$ in a Hilbert space $\mathcal H$
have Gram matrix $G$ if and only if there exists a linear isometry $J\colon\R^r\to\mathcal H$ such that $f_j=Ja_j$ for all for all $j\le N$.

Indeed, if the Gram matrices agree, then
$
  \left\|\sum_j z_j f_j\right\|^2=z^{\T}Gz=\|Az\|^2$ for all $ 
  z\in\R^N.$
Define $J(Az)=\sum_j z_j f_j$. This operator $J$ is well--defined since: if $Az=Az'$, applying the identity to $z-z'$ gives
$\sum_j z_j f_j=\sum_j z'_j f_j$. Since the columns of $A$ span $\R^r$,
the map $J$ is defined on all of $\R^r$. It is linear and preserves norms.
Conversely, a linear isometry preserves all inner products.

We identify $f_j$ with the
vector $(f_j(i)/\sqrt m)_{i=1}^m$ in $\R^m$. An isometric embedding of
$\R^r$ into $\R^m$ exists precisely when $m\ge r$. In this case
\[
  C_m(G)=\sqrt m\min_{J^{\T}J=I_r}\max_{i,j}|(JA)_{ij}|,
  \qquad J\in\R^{m\times r}.
\]
The minimum is attained by standard compactness arguments. Also, $C_m(G)\ge\sqrt\delta$
because $G_{jj}=m^{-1}\sum_i f_j(i)^2$ for every $j$.

When $m=r$, the matrix $J$ is orthogonal. Its rows
$\theta_1,\ldots,\theta_r$ form an orthonormal basis, and
$(JA)_{ij}=\langle a_j,\theta_i\rangle$. We want all $r$ row maxima
$\max_j|\langle a_j,\theta_i\rangle|$ to be small.

We first choose a basis for which the sum of the squares of these
maxima is small. We then balance the maxima by rotating pairs of rows.
If $m>r$, we add $m-r$ zero rows before doing these rotations.
These operations preserve the Gram matrix of the columns.

\begin{lemma}[Choice of basis]\label{lem:basis}
Let $L\ge1$ and suppose that $a_1,\ldots,a_N\in\R^d:\, \|a_j\|\le 1$ satisfy the Bessel type bound 
\begin{equation}\label{bes}
    \sum_j|\langle a_j,w\rangle|^2\le L\|w\|^2
  \end{equation}
   for any $w\in\R^d$.
Then there is an orthonormal basis $\theta_1,\ldots,\theta_d$ such that
\begin{equation}\label{sum}
  \sum_{i=1}^d\max_j|\langle a_j,\theta_i\rangle|^2\le C\log(2L).
\end{equation}
\end{lemma}

We remark that $d$ is a trivial  upper bound
for the sum. We postpone the  proof of  Lemma~\ref{lem:basis} to~\S\,\ref{sec:basis}.

\section{Proofs of  the upper bounds}\label{sec:balance}

\begin{lemma}\label{lem:balance}
Let $w_1,\ldots,w_m$ be the rows of a matrix, and let $t$ be defined as
$t^2=m^{-1}\sum_i\|w_i\|_\infty^2$.
By rotating pairs of rows we can achieve $\|w_i\|_\infty\le3t$ for all $i$.
\end{lemma}

The idea of mixing one function of large sup norm with a block of
uniformly bounded functions goes back to Olevskii~\cite[Lemma~3,
pp.~402--403]{Olevskii66}. 


\begin{proof}
After each rotation we put aside one row of norm at most $3t$
and leave it unchanged from then on. Let $I$ be the set of indices
of the remaining rows. We maintain the inequality
\[
  \sum_{i\in I}\|w_i\|_\infty^2\le kt^2,\qquad k=|I|.
\]
We start with $k=m$ when we  have equality. If all the norms are at most $3t$,
we are done. Otherwise choose a row $u$ of norm $x>3t$.
The bound on the sum ensures that among the remaining rows
there is also a row $v$ of norm $y\le t$.

To decrease the sum of squared norms of the remaining rows by at least
$t^2$, we rotate the pair $u,v$ by setting
\[
  u'=au+bv,\qquad v'=-bu+av, \qquad b=\frac{2t}{x},\qquad a=\sqrt{1-b^2}.
\]
Since $bx=2t$ and $ay\le t$, we have $\|v'\|_\infty\le bx+ay\le3t$.
We put $v'$ aside. Also, $bx-ay\ge t$, so
\[
  \|u'\|_\infty^2\le(ax+by)^2
    =x^2+y^2-(bx-ay)^2\le x^2+y^2-t^2.
\]
Thus the sum for the remaining $k-1$ rows is at most $(k-1)t^2$.
When $k=1$, the last row has norm at most $t$.
\end{proof}

Suppose that $D>0$, $L\ge1$, and
\[
  \max_j G_{jj}\le D,\qquad \|G\|_{\op}\le DL.
\]
By~\eqref{factor}, the vectors $a_j/\sqrt D\in \R^r$ satisfy~\eqref{bes}. Indeed, $\|a_j\|^2=G_{jj}\le D$ and
$\sum_j|\langle a_j,w\rangle|^2=\langle AA^\T w,w\rangle\le DL\|w\|^2$.
Express the original vectors $a_j$ in the basis given by
Lemma~\ref{lem:basis} and add $m-r$ zero rows.
The rows $w_i$ of the resulting matrix satisfy
\[
  mt^2=\sum_{i=1}^m\|w_i\|_\infty^2\le CD\min\{r,\log(2L)\}.
\]
We balance the rows using Lemma~\ref{lem:balance}. The rotations preserve
the inner products of the columns, and the resulting row norms are at
most $3t$. Multiplying the matrix by $\sqrt m$ gives a realization of
height at most $3\sqrt m\,t$. Thus
\begin{equation}\label{general}
  C_m(G)\le C\sqrt{D\min\{r,\log(2L)\}}\qquad(m\ge r).
\end{equation}

For Theorem~\ref{th:given}, take $D=\delta$ and $L=\lambda/\delta$.
For Theorem~\ref{th:class}, take $D=\Delta$ and $L=\min\{N,1/\Delta\}$.
The latter choice is valid since $\|G\|_{\op}\le1$ and
$\|G\|_{\op}\le\tr G\le N\Delta$. In this case
$\log(2L)=\min\{\log(2N),\log(2/\Delta)\}$.

From these considerations we obtain the following  matrix form of the bound.
Suppose that the columns of $A\in\R^{d\times N}$ have norm at most one
and satisfy~\eqref{bes} with $L\ge1$.
The change of basis and the row rotations then give an orthogonal
matrix $Q$ of order $d$ such that
\[
  \sqrt d\,\max_{i,j}|(QA)_{ij}|\le C\sqrt{\log(2L)}.
\]

\section{The proof of Lemma \ref{lem:basis}}\label{sec:basis}

Suppose we have already chosen $d-k$ basis vectors. Let $E_k$ be the
orthogonal complement of their span. Choosing a unit vector $\theta\in E_k$
adds the term
\[
 q(\theta)=\max_j|\langle a_j,\theta\rangle|^2
          =\max_j|\langle P_{E_k}a_j,\theta\rangle|^2
\]
to the sum in~\eqref{sum} and leaves us with $E_k\cap\theta^\perp$.

The shorter the projections $P_{E_k}a_j$, the easier it is to make
$q(\theta)$ small. We will measure their lengths by a single quantity
$M(E_k)$ and bound $q(\theta)$ in terms of the decrease in $M$ at this
step. The resulting bounds will telescope. To choose $\theta$ we use
the following lemma.

\begin{lemma}[Main lemma]\label{lem:dir}
Let $u_1,\ldots,u_N\in\R^k$ have norm at most one and satisfy the
Bessel bound~\eqref{bes} with $L\ge1$. There is a random vector $\theta$
on the unit sphere in $\R^k$ such that almost surely
\begin{equation}\label{dirmax}
  \max_j|\langle u_j,\theta\rangle|^2\le\frac{C\log(2L)}{k}
\end{equation}
and for each unit vector $w\in\R^k$
\begin{equation}\label{dirmom}
  \PP\left\{|\langle w,\theta\rangle|\ge\frac{c}{\sqrt k}\right\}
  \ge\tfrac12.
\end{equation}
\end{lemma}

The distribution of $\theta$ is the same for all $w$. The bound
in~\eqref{dirmax} holds simultaneously for all $u_j$, whereas the
event in~\eqref{dirmom} may depend on $w$. We prove this lemma
in~\S\,\ref{sec:dir}.

The projections $P_{E_k}a_j$ have norm at most one and still
satisfy~\eqref{bes} in $E_k$, since
$\langle P_{E_k}a_j,w\rangle=\langle a_j,w\rangle$ for $w\in E_k$.
Applying~\eqref{dirmax} directly gives $q(\theta)\le C\log(2L)/k$.
Summing over $k$ would introduce a factor $\sum_{k=1}^d 1/k$.
To avoid this loss we rescale the projections at each step.

 For any subspace $E\subset\R^d$ set
\begin{equation}\label{phi}
  p=\lceil\log(2Ld)\rceil,\qquad
  M(E)=\left(\frac1{Ld}\sum_j\|P_Ea_j\|^{2p}\right)^{1/(2p)}.
\end{equation}
The normalization comes from summing~\eqref{bes} over an orthonormal
basis $e_1,\ldots,e_d$ of $\R^d$. Since $\|a_j\|\le1$,
\[
 \sum_j\|P_Ea_j\|^{2p}\le\sum_j\|a_j\|^2
 =\sum_{i=1}^d\sum_j|\langle a_j,e_i\rangle|^2\le Ld.
\]
Thus $M(E)\le1$. Keeping just the largest summand in~\eqref{phi} gives
\begin{equation}\label{bk}
 \max_j\|P_Ea_j\|\le (Ld)^{1/(2p)}M(E)\le2M(E),
\end{equation}
since $\log(Ld)/(2p)\le1/2$.

Write $M_k=M(E_k)$. For $k>p$ we will choose $\theta_k$ so that
$q(\theta_k)\le C\log(2L)M_k/k$ and $M_k-M_{k-1}\ge cM_k/k$.
If $M_k=0$, all the projections vanish and any direction will do.
Otherwise, put $M=M_k$ and $u_j=P_{E_k}a_j/(2M)$. By~\eqref{bk}
these vectors have norm at most one. For $w\in E_k$,
\[
 \sum_j|\langle u_j,w\rangle|^2
 =\frac1{4M^2}\sum_j|\langle a_j,w\rangle|^2
 \le\frac{L}{4M^2}\|w\|^2.
\]
Apply Lemma~\ref{lem:dir} in $E_k$ with the Bessel bound $L/M^2\ge1$.
Multiplying~\eqref{dirmax} by $4M^2$, we obtain almost surely
\begin{equation}\label{cost}
 q(\theta)\le \frac{C_1M^2}{k}\log\frac{2L}{M^2}
             \le C\log(2L)\,\frac{M}{k}.
\end{equation}
For the last inequality, use
$M\log(2L/M^2)=M\log(2L)+2M\log(1/M)\le\log(2L)+2/e$.

We now use~\eqref{dirmom} to estimate the decrease in $M$.
Put $E'=E_k\cap\theta^\perp$ and $v_j=P_{E_k}a_j$. For $v_j\ne0$ set
$Z_j=|\langle v_j/\|v_j\|,\theta\rangle|^2$. Removing the component
along $\theta$ gives
\[
 \|P_{E'}a_j\|^2=\|v_j\|^2-|\langle v_j,\theta\rangle|^2
               =\|v_j\|^2(1-Z_j).
\]
By~\eqref{dirmom}, with probability at least $1/2$ we have
$Z_j\ge\beta/k$ for an absolute $\beta>0$. On this event
$(1-Z_j)^p\le e^{-\beta p/k}$, and elsewhere $(1-Z_j)^p\le1$. Hence
\[
 \E(1-Z_j)^p\le 1-\tfrac12(1-e^{-\beta p/k})\le 1-c\,p/k.
\]
Here we use $p/k\le1$, since concavity gives
$1-e^{-\beta t}\ge(1-e^{-\beta})t$ for $0\le t\le1$.

 We average
each summand in~\eqref{phi} separately. Thus
\[
 \E M(E')^{2p}
 =\frac1{Ld}\sum_{j:v_j\ne0}\|v_j\|^{2p}\E(1-Z_j)^p
 \le(1-c\,p/k)M_k^{2p}.
\]
Since~\eqref{cost} holds almost surely, we can choose $\theta_k$
satisfying~\eqref{cost} for which $M(E')^{2p}$ is at most its mean.
Set $E_{k-1}=E_k\cap\theta_k^\perp$. For $x=M_{k-1}/M_k\in[0,1]$
we have
$
 c\,p/k\le 1-x^{2p}
 \le 2p(1-x).
$
It follows that $M_k-M_{k-1}\ge c_0M_k/k$ with an absolute $c_0>0$.

Starting with $E_d=\R^d$, repeat this step until the dimension is
$s=\min\{p,d\}$. Summing the decreases gives
\[
 \sum_{k=s+1}^d\frac{M_k}{k}
 \le\frac1{c_0}\sum_{k=s+1}^d(M_k-M_{k-1})
 =\frac{M_d-M_s}{c_0}\le\frac1{c_0}.
\]
By~\eqref{cost}, the vectors chosen so far contribute at most
$C\log(2L)$ to~\eqref{sum}.

Any orthonormal basis of $E_s$ contributes at most $4sM_s^2$
by~\eqref{bk}. To bound this last contribution we use the same sum
once more. Since $s\le p\le1+\log(2L)+\log d$ and
\[
 \log d\le\sum_{k=1}^d\frac1k
 \le 1+\frac{s-1}{2}+\sum_{k=s+1}^d\frac1k,
\]
we have $s/2\le 2+\log(2L)+\sum_{k=s+1}^d1/k$. Multiply by $M_s$
and use $M_s\le M_k\le1$ for $k\ge s$ to obtain
\[
 \tfrac12 sM_s^2\le\tfrac12 sM_s
 \le 2+\log(2L)+\sum_{k=s+1}^d\frac{M_k}{k}\le C\log(2L).
\]
This also covers $s=d$, when the sum is empty, and completes the
proof of Lemma~\ref{lem:basis}.\qed

\section{The proof of Lemma \ref{lem:dir}}\label{sec:dir}
We will use the following
\begin{lemma}
Suppose that $K\colon\R^k\to[0,1]$ is even and log-concave, with
$\int K\,d\gamma_k>0$. Let $Y$ have distribution
$K\,d\gamma_k/\int K\,d\gamma_k$. For every unit vector $w$ and
a standard normal random variable $g$,
\begin{equation}\label{tail}
  \PP\{|\langle w,Y\rangle|>t\}\le\PP\{|g|>t\}
  \qquad(t\ge0).
\end{equation}
\end{lemma}
\begin{proof}
Put $S_t=\{x:|\langle w,x\rangle|\le t\}$ and $A_s=\{x:K(x)\ge s\}$.
For $0<s\le1$, the set $A_s$ is convex and symmetric about the origin.
By the Khatri--\v{S}id\'ak inequality~\cite{Khatri,Sidak} for a symmetric
convex set and a slab (see~\cite[Lemma~4.13]{Bansal}),
\[
 \gamma_k(A_s\cap S_t)\ge\gamma_k(A_s)\,\gamma_k(S_t).
\]
If $A_s$ is unbounded, we first intersect it with a ball centered at
the origin and let the radius tend to infinity. Since
$K(x)=\int_0^1\ind_{A_s}(x)\,ds$, integration in $s$ gives
\[
 \int_{S_t}K\,d\gamma_k
 =\int_0^1\gamma_k(A_s\cap S_t)\,ds
 \ge\gamma_k(S_t)\int K\,d\gamma_k.
\]
Dividing by $\int K\,d\gamma_k$ gives
$\PP\{|\langle w,Y\rangle|\le t\}\ge\PP\{|g|\le t\}$,
which proves~\eqref{tail}.
\end{proof}

This comparison is also a special case of the functional Gaussian
correlation inequality applied to $K$ and $\ind_{S_t}$
(see~\cite[p.~4, after Theorem~1.4]{Milman}).

We begin the proof of Lemma \ref{lem:dir}.
We aim to construct a measure $\nu$ on the sphere.
We start with a  standard gaussian measure. We change the
weight of each point $x\in\R^k$ according to the sizes of the inner
products $T_j(x)=\langle u_j,x\rangle$, then keep only points in
an annulus and project them radially onto $S^{k-1}$.

1. We fix $H=\sqrt{2\log(4L)}$. For a standard normal random variable $g$,
Markov's inequality applied to $e^{Hg}$ and $e^{-Hg}$, gives $\PP\{|g|>H\}\le 2e^{-H^2/2}=1/(2L)$.

With $s_+=\max\{s,0\}$, set
\[
 b(t)=1-(|t|-H)_+^3,\qquad f(t)=b(t)_+^3.
\]
Thus $f$ equals one for $|t|\le H$, decreases for $H<|t|<H+1$ and
vanishes for $|t|\ge H+1$. Since $s\mapsto s_+^3$ is $C^2$ and $b$ is
constant near zero, $f$ is $C^2$ throughout $\R$.
\par\nopagebreak
On $\{b>0\}$ put $v=-\log f=-3\log b$. The function $b$ is concave
there, $0<b\le1$, and $|b'|+|b''|\le C$. Although $v''$ is unbounded
near the endpoints, multiplying by $f=b^3$ cancels the denominator
in $v''=3((b')^2-bb'')/b^2$. Since $b$ is constant on $[-H,H]$,
\begin{equation}\label{cut}
 0\le f v''=3b\bigl((b')^2-bb''\bigr)\le C\ind_{\{|t|>H\}}.
\end{equation}
Set $fv''=0$ where $f=0$. Since $v$ is convex on $\{f>0\}$, $f$ is log-concave.

Let $X$ have law $\mu$ on $\R^k$, where
\[
 F(x)=\prod_{j=1}^N f(T_j(x)),\qquad
 Z=\int F\,d\gamma_k,\qquad d\mu=Z^{-1}F\,d\gamma_k.
\]
Since $\|u_j\|\le1$, we have $F=1$ on the ball of radius $H$, so $Z>0$.

Write $R=\|X\|$ and set $B=\{a\sqrt k\le R\le A\sqrt k\}$. We will
choose absolute constants $0<a<A$ so that $\PP(B)\ge1/2$. The desired
measure $\nu$ is the law of $X/R$ conditional on $B$. Thus for
every Borel set $D\subset S^{k-1}$,
\[
 \nu(D)=\frac{\PP\{X/R\in D,\ B\}}{\PP(B)}.
\]
Equivalently, if $\sigma$ is uniform probability measure on $S^{k-1}$,
polar coordinates $x=r\omega$ give
\[
 d\nu(\omega)=\frac{W(\omega)\,d\sigma(\omega)}{\int W\,d\sigma},
 \qquad
 W(\omega)=\int_{a\sqrt k}^{A\sqrt k}
 r^{k-1}e^{-r^2/2}\prod_{j=1}^N f(r\langle u_j,\omega\rangle)\,dr.
\]

We have $W(\omega)>0$ exactly when $a\sqrt k\max_j|\langle u_j,\omega\rangle|<H+1$.

2. To choose constants $a$ and $A$ we need two estimates for $X_w=\langle w,X\rangle$.
We prove below that for every unit vector $w$ and every $t\ge0$,
\[
 \E X_w^2\le1,\qquad \PP\{|X_w|\le t\}\le Ct.
\]
We work \emph{before} conditioning, since restricting $\mu$ to the annulus destroys log-concavity.

Summing the first bound over an orthonormal basis $(e_i)$ gives
$\E R^2\le k$, so $\PP\{R>A\sqrt k\}\le A^{-2}$ by Markov's inequality.
Let $N_a$ count the coordinates with $|X_{e_i}|<2a$.
If $R<a\sqrt k$, then $N_a\ge k/2$, since otherwise at least $k/2$
coordinates would contribute $(2a)^2$ each to $R^2$. By Markov's
inequality and the second bound,
\[
 \PP\{R<a\sqrt k\}\le\PP\{N_a\ge k/2\}
 \le\frac{2\E N_a}{k}
 =\frac2k\sum_{i=1}^k\PP\{|X_{e_i}|<2a\}\le Ca.
\]
Thus $\PP(B)\ge1-A^{-2}-Ca\ge1/2$ for $A$ large enough and $a>0$ small enough.

Let $\theta$ have law $\nu$. Since $|T_j(X)|\le H+1$ almost surely,
the lower bound $R\ge a\sqrt k$ on $B$ gives
\[
 \max_j|\langle u_j,\theta\rangle|
 \le\frac{H+1}{a\sqrt k}\le C\sqrt{\frac{\log(2L)}{k}},
\]
which proves~\eqref{dirmax}.

For~\eqref{dirmom} fix a unit vector $w$. Now we use the upper bound
$R\le A\sqrt k$ on $B$. On this event, $\sqrt k\,|X_w|/R\le t$
implies $|X_w|\le At$. Thus
\[
 \PP\{\sqrt k\,|\langle w,\theta\rangle|\le t\}
 =\frac{\PP\{B\cap\{\sqrt k\,|X_w|\le tR\}\}}{\PP(B)}
 \le 2\PP\{|X_w|\le At\}\le Ct.
\]
Taking $t>0$ small enough that $Ct\le1/2$ gives~\eqref{dirmom}.

3. In order to finish the proof we need to establish the estimates for $X_w=\langle w,X\rangle$ stated above. 
Since $F$ is even and log-concave,~\eqref{tail}
applies to $X$. For every unit vector $w$, we obtain
\[
 \E X_w^2=\int_0^\infty 2t\,\PP\{|X_w|>t\}\,dt
 \le \E g^2=1.
\]
Likewise, integrating against $4t^3$ gives $\E X_w^4\le\E g^4=3$.

To estimate the probability of a thin slab, we adapt the proof of the
Cram\'er--Rao bound in Chewi and Pooladian~\cite[Appendix~A, p.~12]{CP}.
We give the details since the density $\rho=d\mu/dx$ can vanish.
Fix a unit vector $w$ and write $\partial_w$ for differentiation along $w$.
On $\{\rho>0\}$ we have $\rho(x)$ is proportional to $e^{-\|x\|^2/2-V(x)}$ with
\[
 V=-\log F=\sum_j v(T_j),\qquad
 S=-\partial_w\log\rho=\langle w,x\rangle+\partial_wV.
\]
Set $S=0$ elsewhere. To see why $S$ is useful, take
$q_t(z)=\max\{-t,\min\{z,t\}\}$ for $t\ge0$. This bounded function
has derivative $\ind_{(-t,t)}$ almost everywhere. Since $X_w$ has
a density and $-\partial_w\rho=S\rho$, we have
\[
 \begin{aligned}
 \PP\{|X_w|\le t\}
 &=\int_{\R^k}\partial_w\bigl[q_t(\langle w,x\rangle)\bigr]\rho(x)\,dx\\
 &=-\int_{\R^k}q_t(\langle w,x\rangle)\,\partial_w\rho(x)\,dx
   =\E[q_t(X_w)S(X)].
 \end{aligned}
\]
Indeed, we may integrate along lines parallel to $w$, since $q_t$
is absolutely continuous and $\rho$ tends to zero at infinity.
As $|q_t|\le t$, it suffices to bound $\E S(X)^2$.

Differentiating $-\partial_w\rho=S\rho$ and using
$\partial_w S=1+\partial_w^2V$ on $\{\rho>0\}$ gives
\[
 S^2\rho=\partial_w^2\rho+(1+\partial_w^2V)\rho.
\]
At a zero of $\rho$, some factor $f(T_j)$ vanishes along with its
first two derivatives, so the identity still holds if we set
$(\partial_w^2V)\rho=0$ there. The function $F$ and its first two
derivatives are bounded. The Gaussian factor therefore makes
$\partial_w^2\rho$ integrable and ensures that $\partial_w\rho$
vanishes at infinity. Integrating along $w$ gives
$\int\partial_w^2\rho\,dx=0$. Consequently
\[
 \E S(X)^2=1+\E_\mu\partial_w^2V
 =1+\sum_j|\langle u_j,w\rangle|^2\,\E_\mu v''(T_j).
\]
The last equality follows by differentiating each $v(T_j)$ twice.
The coefficients sum to at most $L$ by~\eqref{bes}. We will show that
each expectation is at most $C/L$, which also proves finiteness.

If $u_j=0$, then $v''(T_j)=v''(0)=0$. Fix $j$ with $u_j\ne0$.
To apply~\eqref{cut} we must pair $v''(T_j)$ with $f(T_j)$.
We therefore remove this factor from the density and renormalize.
Write
\[
 F_{-j}=\prod_{i\ne j}f(T_i),\qquad
 d\mu_{-j}=\frac{F_{-j}\,d\gamma_k}{\int F_{-j}\,d\gamma_k},
\]
and denote probability and expectation under $\mu_{-j}$ by
$\PP_{-j}$ and $\E_{-j}$. Since $F=f(T_j)F_{-j}$, we have
\[
 \E_\mu v''(T_j)
 =\frac{\E_{-j}[(fv'')(T_j)]}{\E_{-j}f(T_j)}.
\]
Both numerator and denominator are controlled by the same tail
probability. The product $F_{-j}$ is even and log-concave, so
applying~\eqref{tail} in the direction $u_j/\|u_j\|$ gives
\[
 \PP_{-j}\{|T_j|>H\}\le\PP\{|g|>H/\|u_j\|\}
 \le\PP\{|g|>H\}\le\frac1{2L}.
\]
Here we used $\|u_j\|\le1$.
By~\eqref{cut} the numerator is at most $C/(2L)$, while the
denominator is at least $\PP_{-j}\{|T_j|\le H\}\ge1/2$, since $f=1$
on $[-H,H]$. This proves $\E_\mu v''(T_j)\le C/L$. Hence
\begin{equation}\label{hessian}
  \E_\mu\partial_w^2V
   \le \frac C L\sum_j|\langle u_j,w\rangle|^2\le C.
\end{equation}
We now have $\E S(X)^2\le C$. Returning to the identity for $q_t$
and applying Cauchy--Schwarz gives
\begin{equation}\label{mom}
 \PP\{|X_w|\le t\}=\E[q_t(X_w)S(X)]
 \le t\bigl(\E S(X)^2\bigr)^{1/2}\le Ct.
\end{equation}
This proves the second estimate used to choose the annulus and completes
the proof of Lemma~\ref{lem:dir} and hence of both upper bounds.\qed

{\bf Remarks.}
We state two further properties of the construction without proof.
Neither is needed for the main theorems. For every unit vector $w\in\R^k$,
the random direction $\theta$ constructed above satisfies
\[
 \E|\langle w,\theta\rangle|^2\asymp k^{-1},\qquad
 \E|\langle w,\theta\rangle|^4\asymp k^{-2}.
\]
For any $H\ge\sqrt{2\log(4L)}$, let $X$ be the vector obtained with
this choice of $H$ before conditioning and normalization. With
$R=\|X\|$ and $\varepsilon=CL e^{-H^2/2}$, we have
\[
 (1+\varepsilon)^{-1}I_k\preceq\E[XX^\T]\preceq I_k,\qquad
 \E R^4\le k(k+2),\qquad
 \E(R^2/k-1)^2\le 2/k+2\varepsilon.
\]
For the lower covariance bound, cf.~\cite[Lemma~2(2)]{CP}.

These properties of our measure are somewhat similar to the well--known result by Ball and Prodromou:
for any linear subspace $E\subset\R^n$, one can choose a random vector
$X$ in the cube section $[-1,1]^n\cap E$ so that
$\E\langle X,w\rangle^2\ge\|w\|^2$ for all $w\in E$~\cite[Theorem~1.1]{BP}.
The lower bound on the second moment plays a similar role in
Lemma~\ref{lem:dir}. In our proof of the theorem  we used the stronger
property~\eqref{dirmom}.

\section{Proofs of the lower bounds}\label{sec:lower}

We now prove the lower bound in Theorem~\ref{th:class}. Following Kashin
and Szarek~\cite[p.~238]{KS}, we take a suitable net on the unit sphere in $\R^k$.
For any vector, its projection onto some direction in the net will have
at least half the length of the vector. This gives a lower bound for rank $k$.
We then add small coordinates to raise the rank to $r$.

We scale each of the $M$ points of the net by $\sqrt\Delta/2$ and use
the resulting vectors as columns of a matrix. We need at most $N$ columns,
and the sum of their squared lengths, $M\Delta/4$, must be at most
$1/4$. Thus it suffices to have $M\le T=\min\{N,1/\Delta\}$.

For~\eqref{net}, $3^k$ points suffice, and for $k=1$ a single point
will do. Choose the largest integer $k\le r$ such that $k=1$ or $3^k\le T$.
Then $k\le1+\log_3 T$, and if $k<r$ we have $T<3^{k+1}$. Hence
\begin{equation}\label{size}
  k\asymp\min\{r,\log(2T)\}
  =\min\{r,\log(2N),\log(2/\Delta)\}.
\end{equation}

We seek $M\le T$ unit vectors $u_j\in\R^k$ such that
\begin{equation}\label{net}
  \max_{j\le M}|\langle u_j,v\rangle|\ge\tfrac12\|v\|
  \qquad(v\in\R^k).
\end{equation}
For $k=1$ take $u_1=1$. For $k\ge2$, Vershynin~\cite[Lemma~5.2]{Vershynin}
with $\varepsilon=1$ gives a Euclidean $1$-net $\{u_1,\ldots,u_M\}$ of
the unit sphere with $M\le3^k\le T$. For each unit vector $v$, a nearest point from the net  $u_j$ satisfies
$\langle u_j,v\rangle=1-\tfrac12\|u_j-v\|^2\ge\tfrac12$,
which gives~\eqref{net} by homogeneity.
This is precisely the property of the net used in~\cite[Lemma~3]{net}.

Form a matrix $A_0$ of size $k\times N$ with columns
$\tfrac12\sqrt\Delta\,u_j$ followed by $N-M$ zero columns.
By~\eqref{net}, the vectors $u_j$ span $\R^k$, since only the zero
vector is orthogonal to all of them. Thus $\rank A_0=k$.
Also,
\[
  \|A_0\|_{\Frob}^2=M\Delta/4\le1/4.
\]
If $k<r$, we add $r-k$ rows. In the orthogonal complement of the row
space of $A_0$, choose $r-k$ orthonormal vectors. This is possible
because $N-k\ge r-k$. Multiply them by $\eta\sqrt{\Delta/(r-k)}$
and use them as the rows of a matrix $D$. Here $\eta>0$ is a sufficiently
small absolute constant. Then $\|D\|_{\Frob}=\eta\sqrt\Delta$.
If $k=r$, we add no rows and set $\|D\|_{\Frob}=0$.

Let $A=\bigl(\begin{smallmatrix} A_0\\ D\end{smallmatrix}\bigr)$
and $G=A^{\T}A$. By construction, $\rank G=\rank A=r$. Moreover,
$
  \|G\|_{\op}\le\tr G=\|A_0\|_{\Frob}^2+\|D\|_{\Frob}^2
  \le\tfrac14+\eta^2\Delta<1.
$
The squared norm of each column of $A$ is at most
$(1/4+\eta^2)\Delta<\Delta$, so $G_{jj}<\Delta$ for every $j$.
Thus $G\in\mathcal G_{r,N}(\Delta)$.

Consider any system $f_1,\ldots,f_N\in L_2(\Omega,\PP)$ with Gram
matrix $G$ on an arbitrary probability space $(\Omega,\PP)$.
By~\S\,\ref{sec:reduce}, we have $f_j=Ja_j$ for some linear isometry
$J\colon\R^r\to L_2(\Omega,\PP)$. Set $h_i=Je_i$ for $1\le i\le r$
and $h=(h_1,\ldots,h_k)$. Since the functions $h_i$ are orthonormal
we have 
 $ \E\|h\|^2=\sum_{i=1}^k\|h_i\|_{L_2}^2=k.$

For $j\le M$, split the sum $f_j=\sum_i A_{ij}h_i$ into two parts
corresponding to the rows of $A_0$ and $D$. This gives
\[
 f_j=\tfrac12\sqrt\Delta\,\langle u_j,h\rangle+g_j,\qquad
 g_j=\sum_{i=k+1}^r A_{ij}h_i .
\]
Applying~\eqref{net} to $v=h(\omega)$, we obtain for almost every
$\omega\in\Omega$
\[
 \tfrac14\sqrt\Delta\,\|h\|
 \le\tfrac12\sqrt\Delta\max_{j\le M}|\langle u_j,h\rangle|
 \le\max_{j\le M}|f_j|+\max_{j\le M}|g_j|.
\]
The $L_2$ norm of the left-hand side is $\sqrt{\Delta k}/4$.
We estimate the contribution of the added rows in the same norm.
By orthonormality of the functions $h_i$,
\[
  \left\|\max_{j\le M}|g_j|\right\|_{L_2}^2
  \le\sum_{j\le M}\|g_j\|_{L_2}^2
  =\sum_{j\le M}\sum_{i=k+1}^r A_{ij}^2
  \le\|D\|_{\Frob}^2\le\eta^2\Delta.
\]
Apply the triangle inequality in $L_2$ to the pointwise estimate.
On a probability space the $L_\infty$ norm dominates the $L_2$ norm,
and for a finite family we have
$\|\max_j|f_j|\|_{L_\infty}=\max_j\|f_j\|_{L_\infty}$. Thus
\[
 \max_j\|f_j\|_{L_\infty}
 \ge \left\|\max_{j\le M}|f_j|\right\|_{L_2}
 \ge \tfrac14\sqrt{\Delta k}-\eta\sqrt\Delta
 \ge c\sqrt{\Delta k}.
\]
For the last inequality, any fixed $\eta<1/4$ suffices since $k\ge1$.
Substituting~\eqref{size} gives the desired bound. The matrix $G$
depends only on $r,N,\Delta$. In particular, the same matrix works
for all $m\ge r$. This proves Theorem~\ref{th:class}.\qed

\section*{Acknowledgment}
The research questions, the choice of problems, and the direction of the investigation were
formulated by K. Ryutin. The proof ideas and draft proofs assembled in the present version
were generated in an iterative dialogue with AI. K. Ryutin
 selected the results to be included and is responsible for the independent mathematical
verification and the final form of the manuscript.

\end{document}